\documentclass{article}

\usepackage{amsmath,amsthm}
\usepackage{algorithm}
\usepackage{algpseudocodex}
\usepackage{hyperref}

\newtheorem{theorem}{Theorem}
\newtheorem{lemma}[theorem]{Lemma}
\newtheorem{claim}{Claim}

\theoremstyle{definition}
\newtheorem{definition}{Definition}
\newtheorem{example}{Example}

\title{Polynomial Exchange Distance of Basis Sequences in Graphic Matroids}
\author{Balagopal Komarath and C S Rahul}
\begin{document}

\maketitle

\begin{abstract}
We show that any two compatible ordered sequences of $k$ bases of a finite graphic matroid of rank $r$ can be transformed into one another using $O(kr^4)$ symmetric exchanges.
\end{abstract}

\paragraph{AI disclosure}
We gave ChatGPT the open problem and some ideas for an inductive proof starting from the $k = 2$ case (See \cite{10.1145/3618260.3649660}).
We were initially seeking an upper bound of $r^{O(k)}$ on the exchange diameter.
ChatGPT proposed the exchange-path shortening argument in Lemma~\ref{lem:local-exposure} and used it to derive an upper-bound polynomial in both $r$ and $k$.
We also used ChatGPT in writing the manuscript.
The authors independently checked the proof and revised the exposition to highlight its main ingredients.

\section{Introduction}\label{sec:introduction}

Let $T$ and $U$ be distinct spanning trees of the same graph.
Adding an edge of $U\setminus T$ to $T$ creates a unique cycle, which contains an edge of $T\setminus U$ because $U$ is acyclic.
Deleting such an edge gives a spanning tree with one more edge in common with $U$, so repeating this exchange transforms $T$ into $U$ in $|T\setminus U|$ steps.

The same cycle exchange can be used to construct a spanning-tree pack.
In his proof of the Tutte--Nash-Williams tree-packing theorem, Kaiser swaps edges between one of $k-1$ existing spanning trees and the subgraph of unused edges, preserving the tree and making progress toward connecting that subgraph~\cite{KAISER20121689}.
Rahul and W{\l}odarczyk adapt Kaiser's approach to enumerate tree packs with polynomial delay~\cite{cs2026enumeratingtuplesspanningtrees}.
Once all $k$ trees are in place, we ask how to transform one ordered pack into another with the same edge union while keeping every position a spanning tree.

The spanning trees of a connected graph are the bases of its graphic matroid, a special case of the abstract independence structures introduced by Whitney~\cite{1360292619129718528}.
For bases $B_1$ and $B_2$ and an element $e\in B_1\setminus B_2$, the basis exchange axiom gives an element $f\in B_2\setminus B_1$ such that $(B_1\setminus\{e\})\cup\{f\}$ is a basis.

Brualdi showed that $f$ can be chosen so that $(B_2\setminus\{f\})\cup\{e\}$ is also a basis~\cite{Brualdi_1969}.
Such a swap is called a \emph{symmetric exchange}.
For edge-disjoint spanning trees $T_1$ and $T_2$, swapping $e\in T_1$ and $f\in T_2$ is symmetric exactly when $f$ crosses the cut defined by $T_1\setminus\{e\}$ and lies on the unique cycle in $T_2\cup\{e\}$.

A symmetric exchange preserves the total multiplicity of every element in an ordered sequence of bases.
Two ordered sequences of bases are \emph{compatible} if their element multiplicities agree.
White's conjecture asks whether any two compatible ordered sequences of bases can be joined by symmetric exchanges~\cite{WHITE198081}.

Farber, Richter, and Shank proved connectivity for compatible graphic basis pairs using induction at a vertex of degree two or three~\cite{https://doi.org/10.1002/jgt.3190090303}.
Blasiak established connectivity for graphic basis sequences of arbitrary length~\cite{10.1007/s00493-008-2256-6}.
For a graph whose edge set partitions into $k$ spanning trees, his proof uses a vertex of degree at most $2k-1$.
Larson exhibited two compatible basis pairs of a rank-nine binary matroid that cannot be joined by symmetric exchanges~\cite[Theorem~1.5]{larson2026counterexamplesconjecturesmatroids}.

B\'erczi, M\'atrav\"olgyi, and Schwarcz bounded the exchange distance of compatible basis pairs in rank-$r$ regular matroids by $2r^2$~\cite[Theorem~1.3]{10.1145/3618260.3649660}.
For graphic matroids they obtained the bound $r^2$~\cite[Theorem~4.1]{10.1145/3618260.3649660}.
For fixed rank $r$, Ercan gives an $O_r(k)$ bound for matroids in which compatible ordered basis sequences are connected by symmetric exchanges~\cite{ercan2026whitesconjectureexchangedefects}.
Bai and Zhang give a bound of $r+3(k-2)(r+1)$ for compatible sequences of length $k\geq2$ in rank-$r$ split matroids~\cite{bai2026exchangedistancebasissequences}.
In Section~6(3a) of the full version~\cite{bérczi2023reconfigurationbasispairsregular}, B\'erczi et al.\ ask whether the exchange distance for graphic basis sequences of arbitrary length is bounded by a polynomial in both $k$ and $r$.

\section{Our results}\label{sec:our-results}

We answer B\'erczi, M\'atrav\"olgyi, and Schwarcz's question in the affirmative.

\begin{theorem}\label{thm:main}
Let $M$ be a finite graphic matroid of rank $r$, and let $k$ be a positive integer.
If $\mathbf{B}$ and $\mathbf{B}'$ are ordered sequences of $k$ bases of $M$ in which each ground-set element occurs with the same multiplicity in both sequences, then the basis sequence exchange graph of $M$ for length $k$ contains a path from $\mathbf{B}$ to $\mathbf{B}'$ of length $O(kr^4)$.
\end{theorem}

\section{Preliminaries}\label{sec:preliminaries}

For an overview of graphs, matroids, and matroid unions and their relation to tree packings, see Schrijver \cite{schrijver-book}.
We restate some definitions for convenience.

\begin{definition}[Matroid]\label{def:matroid}
A finite matroid is a pair $M = (E, \mathcal{I})$, where $E$ is a finite ground set and the family $\mathcal{I}$ of independent subsets of $E$ satisfies the following axioms.

\begin{enumerate}
    \item The empty set belongs to $\mathcal{I}$.
    \item If $I \in \mathcal{I}$ and $J \subseteq I$, then $J \in \mathcal{I}$.
    \item If $I, J \in \mathcal{I}$ and $|I| < |J|$, then there exists $e \in J \setminus I$ such that $I \cup \{e\} \in \mathcal{I}$.
\end{enumerate}

A basis of $M$ is an inclusion-maximal independent set.
The third axiom implies that all bases have the same cardinality, called the \emph{rank} of $M$.
\end{definition}

\begin{definition}[Cycle matroid]\label{def:cycle-matroid}
The \emph{cycle matroid} $M(G)$ of a finite undirected multigraph $G = (V,E)$ has ground set $E$ and independent sets $F \subseteq E$ for which $(V,F)$ is a forest.
A loop counts as a cycle of length one, and a pair of parallel edges counts as a cycle of length two.
\end{definition}

\begin{definition}[Graphic matroid]\label{def:graphic-matroid}
A matroid is \emph{graphic} if it is isomorphic to the cycle matroid of a finite undirected multigraph.
\end{definition}

Each basis of $M(G)$ consists of the edges of one spanning tree in each connected component of $G$.
Thus $M(G)$ has rank $|V| - c(G)$, where $c(G)$ is the number of connected components of $G$, including isolated vertices.

\begin{definition}[Basis sequence exchange graph]\label{def:basis-sequence-exchange-graph}
For a matroid $M$ and a positive integer $k$, the \emph{basis sequence exchange graph} has as vertices all ordered $k$-tuples of bases of $M$, with repetition allowed.
Two vertices $\mathbf{B} = (B_1, \ldots, B_k)$ and $\mathbf{B}' = (B'_1, \ldots, B'_k)$ are adjacent if and only if $\mathbf{B}'$ is obtained from $\mathbf{B}$ by a single \emph{symmetric exchange}.
That is, there exist distinct indices $i$ and $j$ and elements $e \in B_i \setminus B_j$ and $f \in B_j \setminus B_i$ such that
\[
B'_i = (B_i \setminus \{e\}) \cup \{f\},
\qquad
B'_j = (B_j \setminus \{f\}) \cup \{e\},
\]
and $B'_\ell = B_\ell$ for all $\ell \notin \{i,j\}$.
\end{definition}

\begin{example}[Cycle matroid of a triangle]\label{ex:triangle-cycle-matroid}
Let $G$ be a triangle with edges $e_1$, $e_2$, and $e_3$.
The full edge set forms a cycle, and each pair of edges forms a spanning tree of $G$.
Thus the bases of $M(G)$ are $\{e_1,e_2\}$, $\{e_1,e_3\}$, and $\{e_2,e_3\}$.
\end{example}

We state Nash-Williams's forest decomposition theorem~\cite{https://doi.org/10.1112/jlms/s1-39.1.12} and the associated definitions for multigraphs because intermediate graphs in the proof may have parallel edges.
For a multigraph $G = (V,E)$ and a vertex set $X \subseteq V$, let $E_G(X)$ be the set of edges with both endpoints in $X$.

\begin{theorem}[Nash-Williams's forest decomposition theorem, 1964]\label{thm:forest-packing}
Let $G = (V,E)$ be a finite undirected multigraph and let $k$ be a positive integer.
The edge set $E$ can be partitioned into $k$ forests, some of which may be empty, if and only if every nonempty vertex set $X \subseteq V$ satisfies
\[
|E_G(X)| \leq k(|X|-1).
\]
\end{theorem}

For a positive integer $k$ and a nonempty vertex set $X$ in a multigraph $G$, the \emph{$k$-forest bound} on $X$ is the inequality $|E_G(X)| \leq k(|X|-1)$.

For a multigraph $G = (V,E)$ with $V$ nonempty and an edge set $F \subseteq E$, applying Theorem~\ref{thm:forest-packing} to the spanning subgraph $H = (V,F)$ tests whether $F$ can be partitioned into $k$ forests.
If $|F| = k(|V|-1)$, then each forest in such a partition has exactly $|V|-1$ edges and is therefore a spanning tree.

\begin{definition}[Tight set]\label{def:tight-set}
Let $H = (V,F)$ be a multigraph whose edge set can be partitioned into $k$ forests.
A nonempty vertex set $X \subseteq V$ is \emph{$k$-tight in $H$} if $|E_H(X)| = k(|X|-1)$.
\end{definition}

In any partition of $F$ into $k$ forests, each forest restricts to a spanning tree on a $k$-tight set $X$ of $H$, since each contributes at most $|X|-1$ edges to $E_H(X)$ and their total reaches that bound.

\begin{definition}[Forest circuit]\label{def:forest-circuit}
A \emph{$k$-forest circuit} of a multigraph $G = (V,E)$ is an inclusion-minimal edge set $C \subseteq E$ that cannot be partitioned into $k$ forests.
\end{definition}

For clarity of exposition, we present our proofs for two ordered $k$-tuples that each partition the edge set of the same connected simple graph $G = (V,E)$ into $k$ spanning trees.
In this setting, $|E| = k(|V|-1)$.
The generalization to Theorem~\ref{thm:main} is presented at the end of the paper.

\section{The three-tree case}\label{sec:three-tree-case}

We use the following result of B\'erczi, M\'atrav\"olgyi, and Schwarcz~\cite[Theorem~4.1]{10.1145/3618260.3649660}.

\begin{theorem}[Two-tree theorem]\label{thm:two-tree-case}
Let $M$ be a finite graphic matroid of rank $r$.
Any two ordered pairs of bases of $M$ with the same multiset union can be joined by at most $r^2$ symmetric exchanges.
\end{theorem}

We prove an exchange distance bound of $2n^3+n^2$ between ordered spanning-tree partitions $(T_1,T_2,T_3)$ and $(U_1,U_2,U_3)$ of an $n$-vertex graph.
In each phase, a shortest alternating cycle selects nonempty sets $X\subseteq T_1\setminus U_1$ and $Y\subseteq U_1\setminus T_1$ such that $T^+=(T_1\setminus X)\cup Y$ is a spanning tree.
We prepare a pair $(S,R)$ with the same union as $(T_2,T_3)$, with $Y\subseteq S$, and with $S^+=(S\setminus Y)\cup X$ a spanning tree.
Theorem~\ref{thm:two-tree-case} first reaches $(S,R)$ from $(T_2,T_3)$ and then realizes the simultaneous replacement by transforming $(T_1,S)$ into $(T^+,S^+)$.
Once the first tree equals $U_1$, a final application of Theorem~\ref{thm:two-tree-case} aligns the other two positions.

The sets $X$ and $Y$ are simply the vertices in the shortest cycle in the following definition.
\begin{definition}[Alternating cycle]\label{def:alternating-cycle}
Let $(T_1,T_2,T_3)$ and $(U_1,U_2,U_3)$ be ordered triples that each partition the edge set of $G$ into spanning trees, and let $F = T_2 \sqcup T_3$.
Form a directed bipartite graph with vertex parts $T_1 \setminus U_1$ and $U_1 \setminus T_1$.
For $x \in T_1 \setminus U_1$ and $y \in U_1 \setminus T_1$, include the arc $x \to y$ if $(T_1 \setminus \{x\}) \cup \{y\}$ is a spanning tree, and include the arc $y \to x$ if $(F \setminus \{y\}) \cup \{x\}$ can be partitioned into two spanning trees.
An \emph{alternating cycle} is a directed cycle in this graph, written as
\[
x_1 \to y_1 \to x_2 \to y_2 \to \cdots \to x_\delta \to y_\delta \to x_1.
\]
\end{definition}

Adding $x$ to $F$ violates the two-forest bound precisely on the $2$-tight sets of $(V,F)$ containing both endpoints of $x$.
The arc $y\to x$ exists exactly when deleting $y$ repairs all these violations, which amounts to requiring both endpoints of $y$ to lie in the least such set.
This leads us to least tight regions.

\begin{lemma}[Least tight region]\label{lem:least-tight-region}
Let $T_2$ and $T_3$ be edge-disjoint spanning trees of a finite undirected multigraph $G = (V,E)$, and let $F = T_2 \sqcup T_3$ and $H = (V,F)$.
Let $e \in E \setminus F$.
There is a unique $2$-tight set $Z$, called the \emph{least tight region} of $e$ in $H$, that contains the endpoints of $e$ and is contained in every $2$-tight set in $H$ containing those endpoints.
The region $Z$ has the following properties.

\begin{enumerate}
\item For every $f \in F$, the set $(F \setminus \{f\}) \cup \{e\}$ can be partitioned into two spanning trees if and only if $f \in E_H(Z)$.
\item The set $E_H(Z) \cup \{e\}$ is a $2$-forest circuit.
\end{enumerate}
\end{lemma}

\begin{proof}
Let $a$ and $b$ be the endpoints of $e$.
Algorithm~\ref{alg:least-tight-region} computes $Z$ by closing the endpoints of $e$ under paths in the two trees.

\begin{algorithm}[H]
\caption{Least tight region}\label{alg:least-tight-region}
\begin{algorithmic}
\Require Edge-disjoint spanning trees $T_2,T_3$ and endpoints $a,b$ of $e$
\State $Z \gets \{a,b\}$
\While{some path from $a$ to a vertex of $Z$ in $T_2$ or $T_3$ leaves $Z$}
    \State Choose such a path and add all its vertices to $Z$
\EndWhile
\State \Return $Z$
\end{algorithmic}
\end{algorithm}

At termination, $Z$ contains the path from $a$ to every vertex of $Z$ in both trees.
Thus $T_2[Z]$ and $T_3[Z]$ are trees on $Z$, so $Z$ is $2$-tight.
Let $W$ be any $2$-tight set containing $a$ and $b$.
Initially $Z \subseteq W$, and whenever $Z \subseteq W$, the chosen path stays in $W$ because both trees induce connected subtrees on $W$.
Therefore $Z$ remains a subset of $W$ throughout the algorithm, which proves that the returned set is the least tight region.

Suppose $f \in E_H(Z)$.
Any vertex set $W$ that violates the two-forest bound after adding $e$ must have been $2$-tight in $H$ and must contain both endpoints of $e$.
Hence $Z \subseteq W$, so removing $f$ reduces the edge count inside $W$ by one and restores its bound.
By Theorem~\ref{thm:forest-packing}, the resulting edge set can be partitioned into two forests.
It has $2(|V|-1)$ edges, so both forests are spanning trees.
Conversely, if $f \notin E_H(Z)$, then $(F \setminus \{f\}) \cup \{e\}$ has $2(|Z|-1)+1$ edges inside $Z$ and violates the two-forest bound.

Finally, $C = E_H(Z) \cup \{e\}$ violates the two-forest bound on $Z$.
Deleting $e$ leaves a subset of $F$, which can be partitioned into two forests.
Deleting any $f \in E_H(Z)$ leaves a subset of $(F \setminus \{f\}) \cup \{e\}$, which can be partitioned into two spanning trees by the exchange criterion.
Thus every single-edge deletion from $C$ can be partitioned into two forests, so $C$ is a $2$-forest circuit.
\end{proof}

We need individual least tight regions to be \emph{separate} by which we mean it should exclude every other $y$-edge and should not have both endpoints of any other $x$-edge.
This lets us prepare the pairs one at a time inside their regions while maintaining that the replacements prepared so far can be made simultaneously in the receiving tree.

\begin{lemma}[Region separation]\label{lem:region-separation}
Let $T_2$ and $T_3$ be edge-disjoint spanning trees of $G = (V,E)$, and let $F = T_2 \sqcup T_3$ and $H = (V,F)$.
Let $(x_1,\dotsc,x_\delta)$ and $(y_1,\dotsc,y_\delta)$ be lists of distinct edges in $E \setminus F$ and $F$, respectively, with $\delta \geq 1$.
Suppose that, for every $i,j \in \{1,\ldots,\delta\}$, the set $(F \setminus \{y_j\}) \cup \{x_i\}$ can be partitioned into two spanning trees if and only if $j=i-1$, with indices taken cyclically.
For each $i$, let $Z_i$ be the least tight region of $x_i$ in $H$ given by Lemma~\ref{lem:least-tight-region}.
Then
\[
y_{i-1} \in E_H(Z_i)
\qquad\text{and}\qquad
x_j, y_{j-1} \notin E_G(Z_i) \quad\text{for every } j \ne i.
\]
\end{lemma}

\begin{proof}
We have $x_i \in E_G(Z_i)$ because $Z_i$ is the least tight region of $x_i$.
By hypothesis, $(F \setminus \{y_{i-1}\}) \cup \{x_i\}$ can be partitioned into two spanning trees.
Property~1 of Lemma~\ref{lem:least-tight-region} then gives $y_{i-1} \in E_H(Z_i)$.

Fix $j \neq i$.
By hypothesis, $(F \setminus \{y_{j-1}\}) \cup \{x_i\}$ cannot be partitioned into two spanning trees, so Property~1 of Lemma~\ref{lem:least-tight-region} gives $y_{j-1} \notin E_H(Z_i)$.
Since $y_{j-1} \in F$, it follows that $y_{j-1} \notin E_G(Z_i)$.
If $x_j$ belonged to $E_G(Z_i)$, then the $2$-tight set $Z_i$ would contain both endpoints of $x_j$, and hence $Z_j \subseteq Z_i$ by the least-tight-region property.
This would imply $y_{j-1} \in E_H(Z_j) \subseteq E_H(Z_i)$, a contradiction.
Therefore $x_j \notin E_G(Z_i)$.
\end{proof}

To prepare a replacement of $f$ by $e$, we need to partition the edges of $F$ in the least tight region of $e$ into two spanning trees, one of which contains $f$ and remains a tree after the replacement.
The lemma below provides this partition by finding a common spanning tree in decompositions of the local $2$-forest circuit after deleting either $e$ or $f$.

\begin{lemma}[Two prescribed edges]\label{lem:prescribed-edges}
Let $C$ be a $2$-forest circuit, let $W$ be the set of vertices incident with edges of $C$, and let $e,f \in C$ be distinct edges.
There is a partition $C=P \sqcup Q$ with $e,f \in Q$ such that $P$, $Q \setminus \{e\}$, and $Q \setminus \{f\}$ are spanning trees on $W$.
Equivalently, $P$ is a spanning tree on $W$, and $(W,Q)$ is connected with a unique cycle containing both prescribed edges.
\end{lemma}

\begin{proof}
Since $C$ contains two distinct edges and a single loop is already a $2$-forest circuit, $C$ is loopless and $|W|\geq 2$.
Each nonempty proper subset of $W$ induces a proper edge subset of $C$, which satisfies the two-forest bound by minimality.
Since $C$ cannot be partitioned into two forests, Theorem~\ref{thm:forest-packing} implies that it violates the bound on $W$.
Deleting any edge restores the bound, so $|C|=2(|W|-1)+1$.

Suppose a vertex $w\in W$ has degree at most two.
Deleting $w$ leaves a proper edge subset of $C$, which admits a partition into two forests by minimality.
Put each edge incident with $w$ into a different forest.
Each added edge attaches $w$ as a leaf in its forest, giving a partition of $C$ into two forests and contradicting that $C$ is a circuit.
Thus every vertex has degree at least three.
The average degree is $2|C|/|W|=4-2/|W|<4$, so some vertex $v$ has degree three.

Write the three incident edges of $v$ as $va,vb,vc$, and delete $va$.
By minimality, $C\setminus\{va\}$ partitions into two forests, and its $2(|W|-1)$ edges force both forests to be spanning trees on $W$.
Each tree contains an edge incident with $v$, so $vb$ and $vc$ belong to different trees and $v$ is a leaf in each.
Deleting $v$ and its leaf edge from each tree gives two spanning trees $S,R$ on $Y=W\setminus\{v\}$ whose edge sets partition the remaining edge set $D$.

Algorithm~\ref{alg:prescribed-decomposition} constructs the partition recursively.
For an edge set $L$ and a vertex set $B$, write $L[B]$ for the edges of $L$ with both endpoints in $B$.

\begin{algorithm}[H]
\caption{\textsc{PrescribedDecomposition}$(C,e,f)$}\label{alg:prescribed-decomposition}
\begin{algorithmic}
\Require A $2$-forest circuit $C$ and distinct edges $e,f\in C$
\Ensure A partition $C=P\sqcup Q$ with $e,f\in Q$ such that $P$, $Q\setminus\{e\}$, and $Q\setminus\{f\}$ are trees on the vertex set of $C$
\State Delete a degree-three vertex $v$ with incident edges $va,vb,vc$, and partition the remaining edge set $D$ into spanning trees $S,R$
\If{both $e$ and $f$ are incident with $v$}
    \State Relabel the incident edges so that $e=va$ and $f=vb$
    \State \Return $(S\cup\{vc\},R\cup\{va,vb\})$
\EndIf
\State Use Algorithm~\ref{alg:least-tight-region} to find the regions in $D$ for $ab,ac,bc$
\If{neither $e$ nor $f$ is incident with $v$}
    \State Relabel the neighbours so that the region $Z$ for $ab$ contains both edges $e,f$
    \State Add a fresh edge $p=ab$ and set $(e',f')\gets(e,f)$
\Else
    \State Interchange $e,f$ if needed and relabel the neighbours so that $e=va$ and the region $Z$ for $ab$ contains $f$
    \State Add a fresh edge $p=ab$ and set $(e',f')\gets(p,f)$
\EndIf
\State $(P,Q)\gets \Call{PrescribedDecomposition}{D[Z]\cup\{p\},e',f'}$
\State Add $S\setminus S[Z]$ to $P$ and $R\setminus R[Z]$ to $Q$
\State Replace $p$ by $va,vb$ in the part containing $p$ and add $vc$ to the other part
\State \Return $(P,Q)$
\end{algorithmic}
\end{algorithm}

We prove correctness by strong induction on $|W|$.
We split into cases based on number of prescribed edges incident with $v$.

\emph{Both prescribed edges are incident with $v$.}
The algorithm labels them $va$ and $vb$.
The tree $S\cup\{vc\}$ spans $W$, and deleting either prescribed edge from $R\cup\{va,vb\}$ leaves $R$ with one edge attaching $v$.
This case includes the base case $|W|=2$, since then all edges are incident with $v$.

\emph{At most one prescribed edge is incident with $v$.}
Assume the algorithm is correct for circuits on fewer than $|W|$ vertices.
The recursive cases use the following claim to select a region.

For the third case, we need the following claim:
\begin{claim}[Three tight regions]\label{clm:three-regions}
Every edge of $D$ lies in at least two of the induced edge sets of the least tight regions for $ab$, $ac$, and $bc$.
\end{claim}

\begin{proof}[Proof of the claim]
If a $2$-tight set $B\subseteq Y$ contains all three neighbours of $v$, then $B\cup\{v\}$ induces at least $2(|B|-1)+3=2|B|+1$ edges of $C$ and violates the two-forest bound.
Thus $B=Y$, since every proper vertex subset of $W$ satisfies that bound.

Any two of the three regions intersect in a shared neighbour.
Each region induces a tree in both $S$ and $R$, so their union and their nonempty intersection also induce trees in both, by uniqueness of paths in a tree.
Their union is therefore tight and contains all three neighbours, so it equals $Y$.
For two such regions $B,B'$, tightness gives
\[
\begin{aligned}
|D[B]\cup D[B']|
  &=2(|B|-1)+2(|B'|-1)-2(|B\cap B'|-1)\\
  &=2(|Y|-1)=|D|.
\end{aligned}
\]
Hence any two of the induced edge sets cover $D$, proving the claim.
\end{proof}

If neither prescribed edge is incident with $v$, Claim~\ref{clm:three-regions} gives a region containing both $e$ and $f$, since each edge belongs to at least two of the three regions.
If exactly one prescribed edge is incident with $v$, label it $e=va$.
The claim gives a region for $ab$ or $ac$ containing $f$, and the algorithm relabels that region as the one for $ab$.
In either case the chosen region $Z$ contains an edge of the loopless graph $(Y,D)$, so its defining pair has distinct endpoints.
By Lemma~\ref{lem:least-tight-region}, adding the fresh edge $p=ab$ gives the $2$-forest circuit $D[Z]\cup\{p\}$.
Its vertex set is $Z$ because $S[Z]$ spans $Z$ and $|Z|\geq 2$.
Since $Z\subseteq Y$, the recursive call has fewer vertices than $W$.
The prescribed edges in the recursive call are distinct and belong to the smaller circuit, so the induction hypothesis gives the required partition on $Z$.

To extend the partition to $D\cup\{p\}$, replace the induced subtree $S[Z]$ by the returned tree $P$ and the induced subtree $R[Z]$ by either of the returned trees $Q\setminus\{e'\}$ and $Q\setminus\{f'\}$.
Replacing an induced subtree by a tree on the same vertices preserves connectivity and the edge count, so the extended partition satisfies the same conditions on $Y$.

When neither prescribed edge is incident with $v$, each of the extended trees $P$, $Q\setminus\{e\}$, and $Q\setminus\{f\}$ gains $v$ by subdivision if it contains $p$ and as a leaf via $vc$ otherwise.
This preserves the tree conditions after either deletion.

When exactly one prescribed edge is $va$, the virtual edge $p$ belongs to the extended $Q$, so $P$ gains a leaf via $vc$.
Deleting $va$ after expansion attaches $v$ via $vb$ to the tree $Q\setminus\{p\}$.
Deleting $f$ after expansion subdivides $p$ in the tree $Q\setminus\{f\}$.
In all cases, the resulting parts partition $C$ and satisfy the required tree conditions.
\end{proof}

We are now ready to present the algorithm that will prepare $(T_2, T_3)$ so that $T_2$ can exchange edges in the alternating cycle with $T_1$.
\begin{lemma}[Preparation]\label{lem:prepare}
Let $T_2$ and $T_3$ be edge-disjoint spanning trees of $G = (V,E)$, and let $F = T_2 \sqcup T_3$.
Let $(x_1, \dotsc, x_\delta)$ and $(y_1, \dotsc, y_\delta)$ be lists of distinct edges in $E \setminus F$ and $F$, respectively, with $\delta \geq 1$.
Suppose that, for every $i,j \in \{1,\ldots,\delta\}$, the set $(F \setminus \{y_j\}) \cup \{x_i\}$ can be partitioned into two spanning trees if and only if $j = i-1 \pmod{\delta}$.
Then the algorithm
\[
\operatorname{\textnormal{\textsc{Prepare}}}(T_2,T_3,(x_1,\dotsc,x_\delta),(y_1,\dotsc,y_\delta))
\]
returns two spanning trees $T'_2$ and $T'_3$ that partition $F$.
Writing $X = \{x_1,\ldots,x_\delta\}$ and $Y = \{y_1,\ldots,y_\delta\}$, we have $Y \subseteq T'_2$ and $(T'_2 \setminus Y) \cup X$ is a spanning tree of $G$.
\end{lemma}

\begin{proof}
Let $H=(V,F)$, and write $L[Z]$ for the edges of an edge set $L$ with both endpoints in $Z$.

The required algorithm is given in Algorithm~\ref{alg:prepare}. 
We use cyclic indices, so $y_0=y_\delta$.

\begin{algorithm}[H]
\caption{\textsc{Prepare}$(T_2,T_3,(x_i)_{i=1}^\delta,(y_i)_{i=1}^\delta)$}\label{alg:prepare}
\begin{algorithmic}
\Require Trees $T_2,T_3$ and edge lists satisfying Lemma~\ref{lem:prepare}
\Ensure A partition of $F$ into spanning trees $T'_2,T'_3$ with $Y\subseteq T'_2$ and $(T'_2\setminus Y)\cup X$ a spanning tree
\State $(S,R)\gets(T_2,T_3)$
\For{$i=1,\ldots,\delta$}
    \State Find the least tight region $Z_i$ of $x_i$ in $H$ using Algorithm~\ref{alg:least-tight-region} on $S,R$
    \State $(P,Q)\gets \Call{PrescribedDecomposition}{E_H(Z_i)\cup\{x_i\},x_i,y_{i-1}}$
    \State Replace $S[Z_i]$ by $Q\setminus\{x_i\}$ and $R[Z_i]$ by $P$
\EndFor
\State \Return $(S,R)$
\end{algorithmic}
\end{algorithm}

We use induction on $t$, the number of iterations.
Let $X_t=\{x_i:1\leq i\leq t\}$ and $Y_t=\{y_{i-1}:1\leq i\leq t\}$.
We maintain that $S,R$ are spanning trees partitioning $F$, that $Y_t\subseteq S$, and that $S^*=(S\setminus Y_t)\cup X_t$ is a spanning tree.
These properties hold initially with $t=0$.

Consider iteration $i=t+1$.
Lemma~\ref{lem:least-tight-region} gives the $2$-forest circuit $E_H(Z_i)\cup\{x_i\}$, and Lemma~\ref{lem:region-separation} places $y_{i-1}$ in $E_H(Z_i)$.
The region $Z_i$ is $2$-tight in $H$, so $S[Z_i]$ and $R[Z_i]$ are trees on $Z_i$.
By Lemma~\ref{lem:prescribed-edges}, the returned edge sets $P$, $Q\setminus\{x_i\}$, and $Q\setminus\{y_{i-1}\}$ are trees on $Z_i$.
Replacing an induced subtree by another tree on the same vertices preserves the full spanning tree.
Thus the updated $S,R$ are spanning trees, and they still partition $F$ because $P$ and $Q\setminus\{x_i\}$ partition $E_H(Z_i)$.

By Lemma~\ref{lem:region-separation}, no edge in $X_t\cup Y_t$ has both endpoints in $Z_i$.
Therefore the update keeps all of $Y_t$ in $S$ and adds $y_{i-1}$ to $S$ through $Q\setminus\{x_i\}$.
Before the update, $S^*[Z_i]=S[Z_i]$ because their differing edges lie outside $E_G(Z_i)$.
Replacing that induced subtree in $S^*$ by $Q\setminus\{y_{i-1}\}$ gives exactly $(S\setminus Y_{t+1})\cup X_{t+1}$ for the updated $S$.
This is a spanning tree, so the invariant holds after iteration $i$.

After $\delta$ iterations, $X_\delta=X$ and $Y_\delta=Y$, giving the claimed properties of the returned pair.
\end{proof}

We now state and prove the main theorem of this section.

\begin{theorem}\label{thm:three-tree-case}
Let $G=(V,E)$ be a connected simple graph on $n$ vertices, and let $(T_1,T_2,T_3)$ and $(U_1,U_2,U_3)$ be ordered triples that each partition $E$ into spanning trees of $G$.
Then $(T_1,T_2,T_3)$ can be transformed into $(U_1,U_2,U_3)$ by at most $2n^3+n^2$ symmetric exchanges.
\end{theorem}

\begin{proof}
Put $r=n-1$.
Algorithm~\ref{alg:three-tree-transformation} applies Theorem~\ref{thm:two-tree-case} to two positions of the current triple at a time.

\begin{algorithm}[H]
\caption{Three-tree transformation}\label{alg:three-tree-transformation}
\begin{algorithmic}
\Require Ordered spanning-tree partitions $(T_1,T_2,T_3)$ and $(U_1,U_2,U_3)$ of $E$
\Ensure A sequence of symmetric exchanges from the first triple to the second
\State Initialize an empty exchange sequence $\mathcal P$
\While{$T_1\ne U_1$}
    \State Find a shortest alternating cycle for the current and target triples (Definition~\ref{def:alternating-cycle})
    \State Let $(x_i)_{i=1}^{\delta},(y_i)_{i=1}^{\delta}$ be its edge lists and let $X,Y$ be their sets
    \State $(S,R)\gets\Call{Prepare}{T_2,T_3,(x_i)_{i=1}^{\delta},(y_i)_{i=1}^{\delta}}$
    \State Append path from $(T_1, T_2, T_3)$ to $(T_1, S, R)$ using the two-tree theorem into $\mathcal P$.
    \State $T^+\gets(T_1\setminus X)\cup Y$, \quad $S^+\gets(S\setminus Y)\cup X$
    \State Append path from $(T_1,S,R)$ to $(T^+,S^+, R)$ using the two-tree theorem into $\mathcal P$
    \State $(T_1,T_2,T_3)\gets(T^+,S^+,R)$
\EndWhile
\State Append path from $(T_1,T_2,T_3)$ to $(T_1,U_2,U_3)$ using the two-tree theorem into $\mathcal P$
\State \Return $\mathcal P$
\end{algorithmic}
\end{algorithm}

To see that an alternating cycle exists whenever $T_1\ne U_1$, put $F=T_2\sqcup T_3$ and $F^*=U_2\sqcup U_3$.
The edge sets that can be partitioned into two forests are the independent sets of a matroid, by Edmonds's matroid union theorem~\cite{Edmonds1965MinimumPO}.
Both $F$ and $F^*$ are bases of this matroid because both have the maximum possible size $2r$.
In a partition of such a basis into two forests, each forest has $r$ edges and is therefore a spanning tree.
The basis exchange property for $T_1$ and $U_1$ in the cycle matroid gives an outgoing arc for every $x\in T_1\setminus U_1$.
Since $U_1\setminus T_1=F\setminus F^*$ and $T_1\setminus U_1=F^*\setminus F$, basis exchange for $F$ and $F^*$ gives an outgoing arc for every $y\in U_1\setminus T_1$.
The finite digraph therefore contains a directed cycle.

A shortest alternating cycle has only its own arcs among its vertices, since any additional arc would give a shorter directed cycle.
Its arcs from the $y$-edges to the $x$-edges therefore give the cyclic exchange condition of Lemma~\ref{lem:prepare}.
Consequently $S,R$ partition $F$, and $S^+$ is a spanning tree.
The first two-tree path is valid because $(T_2,T_3)$ and $(S,R)$ have the same union.

For each $i$, the unique cycle in $T_1\cup\{y_i\}$ contains $x_i$ and no other edge of $X$, by the arcs from the $x$-edges to the $y$-edges on the shortest cycle.
After the simultaneous replacement, the rest of this cycle supplies a path in $T^+$ between the endpoints of $x_i$.
Every removed edge of $T_1$ thus has its endpoints connected in $T^+$, so $T^+$ is connected and, having $r$ edges, is a spanning tree.
The pairs $(T_1,S)$ and $(T^+,S^+)$ partition the same edge set, so the second two-tree path is also valid.

Each iteration adds $\delta\geq 1$ edges of $U_1$ to the first tree and removes only edges outside $U_1$.
After at most $r$ iterations, the first tree equals $U_1$, so the final two-tree path is valid because both remaining pairs partition $E\setminus U_1$.
The two paths per iteration and the final path use at most $2r^3+r^2\leq 2n^3+n^2$ exchanges in total.
\end{proof}

\section{The general case}\label{sec:general-case}

Assume $k\geq 3$, put $q=k-1$, $r=|V|-1$, and $F=T_2\sqcup\cdots\sqcup T_k$, and write $H=(V,F)$.
In the alternating digraph of Definition~\ref{def:alternating-cycle}, include the arc $y\to x$ when $(F\setminus\{y\})\cup\{x\}$ can be partitioned into $q$ spanning trees.
Basis exchange in the cycle matroid and its $q$-fold union gives an outgoing arc at every vertex, so an alternating cycle exists whenever $T_1\ne U_1$.

The proof of Lemma~\ref{lem:least-tight-region} applies to any positive number $q$ of spanning trees by taking the path closure in all $q$ trees and using the $q$-forest bound.
Thus $y\to x$ is present exactly when $y\in E_H(Z_x)$, where $Z_x$ is the least $q$-tight region of $x$.
The proof of Lemma~\ref{lem:region-separation} uses this criterion and the least-region property, so it applies for every $q$ as well.

The high-level view of the general case is as follows:
\begin{enumerate}
    \item Find a shortest alternating cycle and let $X\subseteq T_1\setminus U_1$ and $Y\subseteq U_1\setminus T_1$ be its two edge sets.
    As in the three-tree case, $(T_1\setminus X)\cup Y$ is a spanning tree, and the induced region for each pair $(x_i,y_{i-1})$ excludes the edges of the other selected pairs.
    \item Use Lemma~\ref{lem:local-exposure} to prepare $(T'_2,\ldots,T'_k)$ with $Y\subseteq T'_2$ and $(T'_2\setminus Y)\cup X$ a spanning tree, keeping $T_1$ fixed.
    \item Transform $(T_1, T'_2, \dotsc, T'_k)$ into $(T_1 - X + Y, T'_2 - Y + X, \dotsc, T'_k)$ by the two-tree theorem.
    \item Apply the above steps repeatedly until $T_1 = U_1$.
    \item Freeze each aligned position and repeat on the remaining positions, applying the two-tree theorem when two remain.
\end{enumerate}

The crucial pitfall to avoid is using an induction on $k-1$ trees to prepare $(T_2,\dotsc,T_k)$.
Lemma~\ref{lem:local-exposure} bounds the cost of preparing one pair of edges by $r^3$ symmetric exchanges, independently of the number of trees.

\begin{lemma}[Local exposure]\label{lem:local-exposure}
Let $(T_1,\ldots,T_k)$ be an ordered partition of the edge set of a connected simple graph $G=(V,E)$ into spanning trees, with $k\geq 2$.
Let $e\in T_1$, put $q=k-1$ and $F=T_2\sqcup\cdots\sqcup T_k$, and let $Z$ be the least $q$-tight set in $H=(V,F)$ containing both endpoints of $e$.
For every $f\in E_H(Z)$, there is a sequence of at most $(|Z|-1)^3$ symmetric exchanges among positions $2,\ldots,k$ that produces $(T_1,T'_2,\ldots,T'_k)$ with $f\in T'_2$ and $(T'_2\setminus\{f\})\cup\{e\}$ a spanning tree of $G$.
Every exchanged edge has both endpoints in $Z$.
\end{lemma}

\begin{proof}
Write $L[A]$ for the edges of an edge set $L$ with both endpoints in $A$.
The least tight set $Z$ exists by the path-closure argument of Lemma~\ref{lem:least-tight-region}, applied to paths in all $q$ complementary trees, since $V$ is $q$-tight in $H$.
The restrictions $T_2[Z],\ldots,T_k[Z]$ are spanning trees on $Z$.
Put $D=F[Z]$ and $\rho=|Z|-1$.
We define $C=D\cup\{e\}$ and claim that it is a $q$-forest circuit: it exceeds the $q$-forest bound on $Z$ by one, and every nonempty proper subset of $Z$ satisfies the bound after adding $e$ by the minimality of $Z$.
Deleting any edge of $C$ therefore restores all the bounds in Theorem~\ref{thm:forest-packing}.
We work on $Z$ with a current tuple $(S_2,\ldots,S_k)$ of trees partitioning $D$, initially given by the restrictions of the $T_i$.
Each exchange on $Z$ lifts to the full tuple because replacing an induced subtree by a tree on the same vertices preserves the full spanning tree.

We describe how to find a short exchange path.
Consider a digraph with $C$ as the vertex set and an arc $x\to y$ if some tree $S_i$ contains $y$, omits $x$, and remains a spanning tree after replacing $y$ by $x$.
Let $A$ be the set of vertices in $C$ reachable from $e$, including $e$ itself.
We claim that $A = C$.
Fix $i$.
If $x\in A\setminus S_i$, every edge on the $S_i$-path between the endpoints of $x$ is an out-neighbour of $x$ and therefore belongs to $S_i\cap A$.
It follows that $(Z,S_i\cap A)$ has the same connected components as $(Z,A)$.
Thus each $S_i\cap A$ has maximum size among forests contained in $A$, and these $q$ forests together contain exactly $|A|-1$ edges since they partition $A\setminus\{e\}$.
Hence $A$ cannot be partitioned into $q$ forests, so $A=C$ by circuit minimality.
We can now conclude that $f \in A$, that is, $f$ is reachable from $e$.

The shortest path will have at most $q \rho$ arcs.
This would already eventually give the required polynomial bound as $O(k^2n^4)$.
To eliminate a factor of $k$, we use the argument in this paragraph.
Choose a shortest path $e=x_0\to x_1\to\cdots\to x_\ell=f$.
For each arc $x_j\to x_{j+1}$ there will be some tree $S_i$ that permits this exchange.
Call $S_i$ the witnessing tree for that edge.
Deleting $x_{j+1}$ from $S_i$ gives a cut that $x_j$ crosses.
If $h<j$ and $x_h\in S_i$, then $x_h$ remains in $S_i\setminus\{x_{j+1}\}$ because the path vertices are distinct.
If $h<j$ and $x_h\notin S_i$, crossing the cut would give the shortcut $x_h\to x_{j+1}$, contradicting the shortest path.
Start with the empty forest on $Z$ and add $x_0,\ldots,x_{\ell-1}$ in order.
When adding $x_j$, its endpoints lie on opposite sides of the cut defined by deleting $x_{j+1}$ from the witnessing tree.
Since none of the edges already added crosses this cut, the endpoints of $x_j$ lie in distinct components, and adding $x_j$ preserves acyclicity.
The resulting forest has $\ell$ edges on $Z$, so $\ell\leq |Z|-1=\rho$.

We repeatedly rearrange two trees to obtain a shorter \(e\) to \(f\) path in the updated exchange digraph, until the arc \(e\to f\) is present.
Suppose $\ell\geq 2$, and let $S_i,S_j$ witness the first two arcs $e\to x_1$ and $x_1\to x_2$, respectively.
These trees are distinct because $x_1$ belongs to $S_i$ and is outside $S_j$.
Let $B$ be the least $2$-tight set for $S_i\sqcup S_j$ containing the endpoints of $e$, and put $\Omega=(S_i\cup S_j)[B]$.
The path between the endpoints of $e$ in $S_i[B]$ contains $x_1$, and the path between the endpoints of $x_1$ in $S_j[B]$ contains $x_2$.
Thus $x_1,x_2\in\Omega$.
Let $t$ be the last index with $x_t\in\Omega$, so $t\geq 2$.
By Lemma~\ref{lem:least-tight-region}, $\Omega\cup\{e\}$ is a $2$-forest circuit.
Apply Lemma~\ref{lem:prescribed-edges} to this circuit with prescribed edges $e,x_t$, obtaining $P,Q$.
The pair $(P,Q\setminus\{e\})$ partitions $\Omega$, and $Q\setminus\{x_t\}$ is also a tree on $B$.
The two-tree theorem transforms $(S_i[B],S_j[B])$ into $(P,Q\setminus\{e\})$ in at most $(|B|-1)^2\leq\rho^2$ exchanges, thereby creating the arc $e\to x_t$.

We now show that the shortening above preserves all arcs from $x_t \rightarrow x_{t+1}$ onwards.
Consider an arbitrary such arc $x \rightarrow y$.
If a tree other than $S_i$ or $S_j$ witnesses the arc, it still does so.
Otherwise the witnessing tree is one of the two changed trees, and $y$ has at least one endpoint outside $B$ because $y\notin\Omega$.
Removing $y$ leaves its induced subtree on $B$ connected, so an edge $x$ with both endpoints in $B$ could not reconnect the resulting two components.
Thus $x$ also has at least one endpoint outside $B$.
Contracting the subtree on $B$ gives the same tree before and after the rearrangement, with the same edges outside $B$, so the feasibility of replacing $y$ by $x$ is preserved.
In particular, if $t<\ell$, the first suffix arc $x_t\to x_{t+1}$ must have an unchanged witnessing tree because $x_t$ has both endpoints in $B$.

Since shortening preserves the suffix, the arc $e\to f$ is obtained after at most $\rho-1$ shortenings.
Now, if the witnessing tree is in a position other than $2$, use the two-tree theorem to exchange that tree with the tree in position $2$, at a cost of at most $\rho^2$ exchanges on $Z$.
The total cost is at most $(\rho-1)\rho^2+\rho^2=\rho^3$ as required.

Lifting the exchanges from $Z$ gives $f\in T'_2$ and makes $(T'_2\setminus\{f\})\cup\{e\}$ a spanning tree by the same induced-subtree replacement argument.
\end{proof}

We now describe how to apply Lemma~\ref{lem:local-exposure} to the high-level view presented at the beginning of this section.
In Step 2, apply Lemma~\ref{lem:local-exposure} to each pair $(x_i,y_{i-1})$ of the shortest alternating cycle, with cyclic indices and position $2$ as the receiving position.
Let $S$ be the current tree in position $2$, and let $X_t$ and $Y_t$ be the sets of entering and leaving edges of the first $t$ pairs.
As in the proof of Lemma~\ref{lem:prepare}, maintain $Y_t\subseteq S$ and that $S^*=(S\setminus Y_t)\cup X_t$ is a spanning tree.
By region separation, the region for the next pair contains no edge of $X_t\cup Y_t$, so $S$ and $S^*$ induce the same subtree there.
The local exchanges replace this subtree in $S$ and expose the replacement of $y_t$ by $x_{t+1}$ within the new subtree.
Install the new subtree in $S^*$ and make that replacement there to obtain the invariant for $t+1$.
After all $\delta=|X|=|Y|$ pairs have been processed, the invariant gives the prepared tree required for the two-tree call in Step 3.

Each phase gains $\delta$ target edges in the first tree and costs at most $\delta r^3+r^2$ symmetric exchanges.
The gains sum to at most $r$ while aligning one tree, so the cost per aligned position is at most $r^4+r^3$.
For $k\geq 2$, fix each aligned position and finish the last two positions with the two-tree theorem, for a total of at most $(k-2)(r^4+r^3)+r^2$ exchanges.

\paragraph{Unused edges}

Let $A$ and $B$ be the unused edge sets of the initial and target packs.
If $A=B$, apply the preceding argument on $(V,E\setminus A)$.

For $A\ne B$, we also allow the move studied by Hanaka et al.~\cite{hanaka_et_al:LIPIcs.ISAAC.2024.38}, which replaces a tree edge by an unused edge whenever the resulting edge set is a spanning tree.
The current and target used sets $F$ and $F^*=E\setminus B$ are bases of the $k$-fold union of the cycle matroid, since each consists of $k$ disjoint spanning trees and has the maximum size $kr$.
When $F\ne F^*$, basis exchange gives $f\in F\setminus F^*$ and $e\in F^*\setminus F$ such that $(F\setminus\{f\})\cup\{e\}$ is a union basis.
The $k$-tight exchange criterion puts $f$ in the least tight region of $e$ in $(V,F)$, so the proof of Lemma~\ref{lem:local-exposure} with $q=k$ exposes this replacement in at most $r^3$ symmetric exchanges among the current trees.
Each replacement increases $|F\cap F^*|$ by one, so after at most $|A\setminus B|(r^3+1)$ moves the used sets agree and the preceding argument applies.
In particular, if $|A\setminus B|=1$, the packs immediately before and after the replacement share $k-1$ trees.

\paragraph{Graphic Matroids}

We now prove Theorem~\ref{thm:main} using a reduction to spanning tree packs on simple graphs.
\begin{proof}[Proof of Theorem~\ref{thm:main}]
For $r=0$ all bases are empty, and for $k=1$ compatibility forces the two bases to be equal.
Represent $M$ as the cycle matroid of a multigraph $G$, and let $m_e$ be the common multiplicity of edge $e$ in the two sequences.
Delete the edges of multiplicity zero, including all loops.
The remaining graph contains a basis of $M$, so it has the same connected components as $G$.
Following Blasiak's parallel-copy reduction~\cite[Section~2]{10.1007/s00493-008-2256-6}, replace each remaining edge $e$ by $m_e$ distinguishable parallel copies with the same endpoints as $e$.
In each sequence, assign these copies bijectively to the occurrences of $e$.
The two lifted sequences each partition the entire set of copies, and each lifted basis consists of a spanning tree in every connected component.

The spanning-tree argument applies to connected loopless multigraphs because Theorem~\ref{thm:forest-packing} and Lemma~\ref{lem:prescribed-edges} allow parallel edges, the path arguments allow fundamental cycles of length two, and the two-tree theorem holds for graphic matroids.
Apply the argument to the two packs on each connected component, keeping the other components fixed during its exchanges.
If the component ranks are $r_i$, then $\sum_i r_i=r$ and the total length is $O(k\sum_i r_i^4)=O(kr^4)$.

Project every copy to its original edge.
Each lifted basis contains at most one copy of each edge because it is a forest, so each projected position is a basis of $M$.
An exchange of copies of the same original edge leaves the projected sequence unchanged and can be omitted.
For copies of distinct original edges, the incoming original edge is absent from its destination basis before the exchange, since otherwise the resulting lifted basis would contain two parallel copies of that edge.
Thus every remaining step projects to a symmetric exchange, giving the required path of length $O(kr^4)$.
\end{proof}

\bibliographystyle{plain}
\bibliography{ref}

\end{document}